\documentclass[11pt]{amsart}
\usepackage{amsmath}
\usepackage{amssymb}
\usepackage{amsthm}
\usepackage{amscd}
\usepackage{enumerate}
\usepackage{enumitem}
\usepackage{verbatim}
\usepackage[all]{xy}
\usepackage{mathrsfs}
\usepackage{mathabx}
\usepackage{url}
\usepackage{hyperref}

\theoremstyle{plain}
\newtheorem{thm}{Theorem}[section]
\newtheorem{prop}[thm]{Proposition}
\newtheorem{lem}[thm]{Lemma}
\newtheorem{cor}[thm]{Corollary}

\theoremstyle{definition}

\newtheorem{rmk}[thm]{Remark}

\newcommand{\Aut}{\mathrm{Aut}}

\newcommand{\End}{\mathrm{End}}

\newcommand{\Fr}{\mathrm{Fr}}

\newcommand{\Hom}{\mathrm{Hom}}

\newcommand{\prjt}{\mathrm{pr}}

\newcommand{\rank}{\mathrm{rank}}

\newcommand{\Supp}{\mathrm{Supp}}
\newcommand{\Sym}{\mathrm{Sym}}

\newcommand{\cB}{\mathcal{B}}

\newcommand{\cE}{\mathcal{E}}

\newcommand{\bF}{\mathbb{F}}

\newcommand{\bQ}{\mathbb{Q}}

\newcommand{\bZ}{\mathbb{Z}}

\newcommand{\frn}{\mathfrak{n}}

\newcommand{\Cinf}{\mathbb{C}_{\infty}}

\makeatletter
    
    \@addtoreset{equation}{section}
\makeatother

\makeatletter
\renewcommand{\p@enumii}{}
\makeatother

\begin{document}

\title[Periodicity of slopes of Drinfeld cuspforms]{Periodicity of slopes of Drinfeld cuspforms of level $
\Gamma_1(t^r)$}

\author{Shin Hattori}
\address{Department of Natural Sciences, Tokyo City University, 1-28-1 Tamazutsumi, Setagaya-ku, Tokyo 158-8557, Japan}

\date{\today}


\begin{abstract}
Let $p$ be a rational prime, let $q>1$ be a power of $p$ and let $\bF_q$ be the field of $q$ elements. 
Let $k\geq 2$ and $r\geq 1$ be integers. Let $S_k(\Gamma_1(t^r))$ be the $\Cinf$-vector space of Drinfeld cuspforms of rank two, 
level $\Gamma_1(t^r)$ and weight $k$ over $
\bF_q(t)$.
In this paper, we prove that for any integer $s\geq 1$, the $s$-th smallest distinct finite $t$-adic slope of the Hecke operator $U_t$ 
on $S_k(\Gamma_1(t^r))$, together with its multiplicity, is eventually 
periodic in the weight $k$, with a period that is a power of $p$. 
\end{abstract}

\maketitle



\section{Introduction}\label{SecIntro}

Let $p$ be a rational prime and let $q>1$ be a power of $p$. Let $\bF_q$ be the field of $q$ elements and let $A=\bF_q[t]$ be the polynomial ring over $
\bF_q$.
Let $F=\bF_q(t)$, $F_\infty=\bF_q((1/t))$ and let $\Cinf$ be the $(1/t)$-adic completion of an algebraic closure of $F_\infty$. Let $\Omega=\Cinf\setminus 
F_\infty$ be the 
Drinfeld upper half plane. Let $\bar{F}$ be the algebraic closure of $F$ in $\Cinf$. Fix an extension $v_t$ of the $t$-adic additive valuation on $F$ to $\bar{F}$ 
normalized as 
$v_t(t)=1$.

Let $k\geq 2$ and $r\geq 1$ be integers. Let
\[
\Gamma_1(t^r)=\left\{g\in\mathit{SL}_2(A)\ \middle|\ g\equiv \begin{pmatrix}
	1&*\\0&1
\end{pmatrix}\bmod t^r\right\}.
\]
We denote by $S_k(\Gamma_1(t^r))$ the $\Cinf$-vector space of Drinfeld cuspforms of rank two, level $\Gamma_1(t^r)$ and weight $k$.

Define the $U_t$ operator on $S_k(\Gamma_1(t^r))$ by
\[
(U_tf)(z)=\frac{1}{t}\sum_{b\in \bF_q}f\left(\frac{z+b}{t}\right)
\]
for any $f\in S_k(\Gamma_1(t^r))$ and $z\in \Omega$. 
Since $U_t$ preserves an $A$-lattice in $S_k(\Gamma_1(t^r))$ \cite[Proposition 2.2]{Ha_DMBF}, every eigenvalue of $U_t$ is integral over $A$.
For any eigenvalue $\alpha$ of $U_t$, we refer to $v_t(\alpha)$ as 
a ($t$-adic) slope of $U_t$ in $S_k(\Gamma_1(t^r))$. 
Similarly, for any $F$-vector space $V$ of finite dimension, $F$-linear endomorphism $T:V\to V$ and eigenvalue $\alpha$ of $T$,
we refer to $v_t(\alpha)$ as a slope of $T$ in $V$. Slopes for nonzero eigenvalues are finite,
and the slope of the eigenvalue zero is infinite.

For any $\alpha\in \bQ_{\geq 0}$, we denote by $d(\Gamma_1(t^r),k,\alpha)$ the multiplicity of slope $\alpha$ of $U_t$ 
in $S_k(\Gamma_1(t^r))$. Write
\[
\alpha_1(\Gamma_1(t^r),k)<\alpha_2(\Gamma_1(t^r),k)<\cdots
\]
for the distinct finite slopes of $U_t$ in $S_k(\Gamma_1(t^r))$.

It has been observed that for any integer $s\geq 1$, the $s$-th smallest distinct finite slope of $U_t$ in $S_k(\Gamma_1(t))$, along with its multiplicity, forms a 
periodic 
sequence of $p$-power period 
when $k$ 
increases (see, for example, \cite[\S4]{Ha_GVt}). For $p=q=2$, the table in \cite[\S4]{Ha_GVt} suggests that the third smallest distinct finite slope in 
$S_k(\Gamma_1(t))$ is the repetition of 
\[
2^{\mathbf{1}}, \tfrac{5}{2}^{\mathbf{2}}, 3^{\mathbf{3}},\tfrac{7}{2}^{\mathbf{2}}, 2^{\mathbf{1}}, 4^{\mathbf{1}}, 3^{\mathbf{1}},4^{\mathbf{1}},
\]
where bold numbers denote multiplicities. However, the same table also shows that the fifth smallest distinct finite slope exists for $k=12$ but not for $k=13$.
This suggests that the right formulation is that there should 
exist an integer $k_0\geq 2$ such that for any $k\geq k_0$, the $s$-th smallest distinct finite slope in 
$S_k(\Gamma_1(t))$, together with its multiplicity, forms a periodic sequence of $p$-power period.

In this paper, we prove the eventual periodicity of the finite slopes of $U_t$ in $S_k(\Gamma_1(t^r))$ and their multiplicities in that sense, as follows.

\begin{thm}[Theorem \ref{ThmPeriodicity}]\label{ThmIntro}
	Let $s\geq 1$ be an integer and let $C=(pq)^{s-1}-1$. Let $N\geq 1$ be an integer satisfying
	\[
	p^{N}>\frac{1}{2}\left(C+\frac{1}{2}\right)^2.
	\] 
	Then, for any integer $k\geq C+2$, there exist at least $s$
	distinct finite slopes of $U_t$ in $S_k(\Gamma_1(t^r))$ and
	\[
	\begin{aligned}
		\alpha_s(\Gamma_1(t^r),k)&=\alpha_s(\Gamma_1(t^r),k+p^N),\\
		d(\Gamma_1(t^r),k,\alpha_s(\Gamma_1(t^r),k))&=d(\Gamma_1(t^r),k+p^N,\alpha_s(\Gamma_1(t^r),k+p^N)).
	\end{aligned}
	\]
	Namely, the $s$-th smallest distinct finite slope in $S_k(\Gamma_1(t^r))$, together with its multiplicity, is eventually periodic in the weight $k$ 
	with period 
	$p^N$.
\end{thm}

As remarked in \cite[\S4]{Ha_GVt}, Theorem \ref{ThmIntro} can be viewed as a function field analogue of Emerton's theorem \cite[Theorem 1.1]{Emerton}, which says 
that for even $k\geq 12$, the smallest $2$-adic slope of $U_2$ on the space of elliptic cuspforms of level $\Gamma_0(2)$ and weight $k$ repeats after eight 
successive even weights (see also \cite[p.~4]{Buz_Q}).

For harmonic cocycles for $\mathit{GL}_3$, which conjecturally correspond to Drinfeld cuspforms of rank three, B\"{o}ckle, Gr\"{a}f and Kaiser observe
analogous 
periodic patterns of 
slopes in their computation \cite[\S6, (6)]{BGK}.
Beyond periodicity, de Vries proposes a conjectural description of all the finite $t$-adic slopes in $S_k(\Gamma_1(t))$ for $p=q=2$ \cite[Conjecture 3.8]{DeV}. 

Let us outline the proof of Theorem \ref{ThmIntro}. First of all, the constancy theorem \cite[Theorem 1.1 (1)]{Ha_DMDia} reduces the problem to the case $r=1$.
In that case, it is mentioned in \cite[\S4]{Ha_GVt} that a uniform upper bound for the $s$-th smallest distinct finite slope independent of the weight $k$
would imply the desired periodicity. In fact, Theorem \ref{ThmIntro} is a consequence of the following uniform upper bound, which is far weaker than what is 
expected in \cite[\S4]
{Ha_GVt}.

\begin{thm}[Theorem \ref{ThmUniformBound} (\ref{ThmUniformBound_Dist})]\label{ThmIntro-UniformBound}
	For any integer $s\geq 1$, set $P_s=(pq)^{s-1}$. Then we have
	\[
	k\geq P_s+1\quad \Rightarrow \quad \alpha_s(\Gamma_1(t), k)\leq P_s-1.
	\]
\end{thm}

We will show Theorem \ref{ThmIntro-UniformBound} by induction on $s$. The induction hypothesis is that at least $s-1$ distinct slopes are at most $P_{s-1}-1$.
Note that, by the Bandini--Valentino formula \cite{BV0}, a representing matrix of $U_t$ is such that every entry in the $i$-th column 
lies in $\bF_q t^i$, with columns indexed from zero \cite[(2.1)]{Ha_GVt}. This will give an upper bound for the number of slopes at most $P_{s-1}-1$ (Lemma 
\ref{LemNCBound}).
To proceed, we need to show a lower bound for the number of slopes at most $P_s-1$: combining the lower bound with the upper bound, we deduce that 
there exists a slope in the interval $(P_{s-1}-1,P_s-1]$ and thus
at least $s$ 
distinct slopes are at most $P_s-1$.

Let $n=k-2$. For the tautological representation $V$ of $\mathit{GL}_2(F)$, let $(\Delta_{n}^\star)^\vee=(\Sym^n(V^\vee))^\vee$ be the dual of the $n$-th symmetric 
power representation of the dual of $V$. For any $b\in \bF_q$ and $c\in 
\bF_q^\times$, 
let
\[
u_b=\begin{pmatrix}
	1&b\\0&1
\end{pmatrix},\quad v_c=\begin{pmatrix}
1&-c\\c^{-1}&0
\end{pmatrix},\quad \tau=\begin{pmatrix}
1&0\\0&t
\end{pmatrix}.
\] 
Define an element $\cB$ of the group ring $F[\mathit{SL}_2(\bF_q)]$ by
\[
\cB=\sum_{b\in \bF_q} [u_b]-\sum_{c\in \bF_q^\times} [v_c],
\]
which we also regard as an element of $F[\mathit{GL}_2(F)]$ naturally. Then the multiset of slopes in $S_k(\Gamma_1(t))$ equals that of the action of $\cB\tau$ 
on $(\Delta_{n}^\star)^\vee$ \cite[Lemma 4.2]{Ha_DMtHI}. 

As explained in \cite[\S3]{Ha_DMtHI}, each Jordan--H\"{o}lder factor $W^\star_{n-2a,a}$ of 
the left $F[\mathit{GL}_2(F)]$-module $
(\Delta_{n}^\star)^\vee$ has a basis $f_{\underline{i}}^\wedge$ indexed by
\[
\underline{i}\in \{0,\ldots,l_0\}\times\cdots \times\{0,\ldots,l_\mu\},
\]
where $a$ is an integer and $n-2a=\sum_{\nu=0}^\mu l_\nu p^\nu$ is the base-$p$ expansion.
We order this basis by increasing $w(\underline{i})=\sum_{\nu=0}^\mu i_\nu p^\nu$, equivalently, in colexicographic order. We have a decomposition
\[
W^\star_{n-2a,a}=\bigoplus_{e=0}^{q-2} W^\star_{n-2a,a,e},
\]
where $W^\star_{n-2a,a,e}$ is the $F$-subspace generated by the $f_{\underline{i}}^\wedge$ satisfying $w(\underline{i})\equiv e\bmod q-1$.
By \cite[Lemma 4.5]{Ha_DMtHI}, the $F$-subspace $W^\star_{n-2a,a,e}$ is stable under the actions of $\cB$ and $\tau$. 
Then \cite[Theorem 5.1]{Ha_DMtHI} shows that finite slopes of the action of $
\cB\tau$ on $W^\star_{n-2a,a,e}$ can be read off from the location of pivots in the rank profile matrix of the action of $\cB$ on the same subspace.

This implies that, if $a<P_s$ and a
pivot lies in the northwest principal submatrix $C_a^{P_s}$ of the action of $\cB$ on $W^\star_{n-2a,a}$ corresponding to the $\underline{i}$ with 
$w(\underline{i})<P_s$, 
then the associated slope is at most $P_s-1$. Thus,
for any $a<P_s$, the number of slopes at most $P_s-1$ in  
$W^\star_{n-2a,a}$, counted with multiplicity, is at least $\rank(C^{P_s}_a)$.

Now the key point is that $C^{P_s}_a$ equals a matrix representing the action of $\cB$ on $W^\star_{\bar{l},0}$, where $\bar{l}$ is the remainder of
$n-2a$ by $P_s$ (Lemma \ref{LemSubmatSmallSlope}). 
Since $\cB$ acts nontrivially on each Jordan--H\"{o}lder factor of the left $\bar{F}[\mathit{SL}_2(\bF_q)]$-module $W^\star_{\bar{l},0}\otimes_F\bar{F}$,
we have a lower bound of $\rank(C^{P_s}_a)$ by the length of this left $\bar{F}[\mathit{SL}_2(\bF_q)]$-module (Lemma \ref{LemRankLowerBound}).
This will lead to the desired lower bound for the number of slopes at most $P_s-1$.

\subsection*{AI disclosure}
During mathematical discussions with the author, ChatGPT (OpenAI), using the GPT-6 Astra Pro model, developed the proof strategy for Theorem \ref{ThmIntro}. 
The author 
checked the arguments and 
wrote the initial manuscript. 
The AI model was subsequently used for discussing the arguments, proofreading the manuscript and improving the exposition. 
The author is responsible for the mathematical 
content 
and the final text.

\subsection*{Acknowledgments}
This work was supported by JSPS KAKENHI Grant Number 26K06733.



\section{Dual symmetric power representations and their Jordan--H\"{o}lder factors}\label{SecDualSym}

We adopt the convention that indexing of rows and columns in matrices starts with zero.
For a matrix $C\in M_d(K)$ with entries in a field $K$ and integers $u,v\in\{0,\ldots,d-1\}$, we denote by $C_{u,v}$ the $(u,v)$-entry of $C$.

For any group $G$ and field $K$,
let $K[G]$ be the group ring of $G$ over $K$. For any $g\in G$, we denote by $[g]\in K[G]$
the corresponding element. We denote $[g]$ also by $g$ when no confusion can arise. For any representation
\[
\rho:G\to \Aut(V)
\]
of $G$ on a $K$-vector space $V$,
we denote by the same symbol $\rho$ the $K$-algebra homomorphism
\[
K[G]\to \End(V)
\]
induced by $\rho$. 

For any integer $m\geq 0$, let $\Delta^\star_m$ be the $F$-subspace of the polynomial ring $F[X,Y]$ consisting of homogeneous polynomials of degree $m$.
Define a left action of $\mathit{GL}_2(F)$ on $\Delta^\star_m$ by
\[
g\star P(X,Y):= P((X,Y){}^t\! g^{-1})
\]
for any $g\in \mathit{GL}_2(F)$ and $P(X,Y)\in \Delta^\star_m$. 

We also define a natural left action of $\mathit{GL}_2(F)$ on
\[
(\Delta_m^\star)^\vee:=\Hom_F(\Delta^\star_m,F)
\]
as follows. For any $\omega^\star\in (\Delta_m^\star)^\vee$ and $P(X,Y)\in \Delta^\star_m$, let
\begin{equation}\label{EqnActionDualStar}
	\begin{aligned}
		(g\star\omega^\star)(P(X,Y))&:=\omega^\star(g^{-1}\star P(X,Y))=\omega^\star(P((X,Y){}^t\! g)).
	\end{aligned}
\end{equation}

For any $j\in \{0,\ldots,m\}$, let $(X^{m-j}Y^j)^\vee$ be the unique element of $(\Delta_m^\star)^\vee$ satisfying
\[
(X^{m-j}Y^j)^\vee(X^{m-i}Y^i)=\delta_{i,j}
\]
for any $i\in \{0,\ldots,m\}$. We denote by $\rho_m^\star(g)$ the representing matrix of the action $\star$ on $(\Delta_m^\star)^\vee$ with respect to the 
ordered basis
\[
\Sigma^\vee_m=((X^m)^\vee, (X^{m-1}Y)^\vee,\ldots,(XY^{m-1})^\vee,(Y^m)^\vee)
\]
of $(\Delta_m^\star)^\vee$ so that
\[
\begin{aligned}
	g\star &((X^m)^\vee, (X^{m-1}Y)^\vee,\ldots,(XY^{m-1})^\vee,(Y^m)^\vee)\\&=((X^m)^\vee, (X^{m-1}Y)^\vee,\ldots,(XY^{m-1})^\vee,(Y^m)^\vee)\rho^\star_m(g).
\end{aligned}
\]

For any integers $s\geq 0$ and $d\geq 1$, the $p^s$-th power Frobenius endomorphism $\Fr^{(s)}:F\to F$ defines the homomorphism
\[
\Fr^{(s)}:\mathit{GL}_d(F)\to \mathit{GL}_d(F),\quad (c_{i,j})_{i,j}\mapsto (c_{i,j}^{p^s})_{i,j}.
\] 
We denote by $((\Delta_m^\star)^\vee)^{(s)}$ the $F$-vector space $(\Delta^\star_m)^\vee$ on which
$\mathit{GL}_2(F)$ acts by the composition 
\[
\Fr^{(s)}\circ \rho^\star_m: \mathit{GL}_2(F)\to \mathit{GL}_{m+1}(F)\to \mathit{GL}_{m+1}(F)
\] 
with respect to the ordered basis $\Sigma^\vee_m$.

Let $m\geq 0$ and $a$ be integers. Let
\[
m=m_0+m_1 p+\cdots+ m_\mu p^\mu,\quad m_\nu\in\{0,\ldots,p-1\}
\]
be the base-$p$ expansion of $m$. Put
\[
W_{m,a}^\star:=\mathrm{det}^{a}\otimes \bigotimes_{\nu=0}^\mu ((\Delta_{m_\nu}^\star)^\vee)^{(\nu)},
\]
which is an $F$-vector space of dimension $d_m:=\prod_{\nu=0}^\mu(m_\nu+1)$.
The action of $\mathit{GL}_2(F)$ on $W^\star_{m,a}$ induced by $\star$ is also denoted by $\star$.

For any $\underline{i}=(i_\nu)_{\nu\in \{0,\ldots,\mu\}}\in \{0,\ldots,m_0\}\times \cdots\times \{0,\ldots,m_\mu\}$, let
\[
\begin{aligned}
	f_{\underline{i}}^\wedge&:=(X^{m_0-i_0}Y^{i_0})^\vee\otimes \cdots \otimes (X^{m_\mu-i_\mu}Y^{i_\mu})^\vee\in W_{m,a}^\star.
\end{aligned}
\]
Denote by $T^\wedge_m$ the ordered basis of $W_{m,a}^\star$ defined by arranging
\[
f_{\underline{i}}^\wedge,\quad \underline{i}\in \{0,\ldots,m_0\}\times \cdots \times\{0,\ldots,m_\mu\}
\]
in the colexicographic order. Let
\[
w(\underline{i})=\sum_{\nu=0}^\mu i_\nu p^\nu.
\]
Then $\underline{i}<\underline{i}'$ in the colexicographic order if and only if $w(\underline{i})<w(\underline{i}')$ \cite[(3.3)]{Ha_DMtHI}.
Let
\[
\rho^\star_{m,a}:\mathit{GL}_2(F)\to \mathit{GL}_{d_m}(F)
\]
be the matrix representation of the action $\star$ of $\mathit{GL}_2(F)$ on $W_{m,a}^\star$
with respect to the ordered basis $T_m^\wedge$. 
Let
\[
\tau=\begin{pmatrix}
	1&0\\0&t
\end{pmatrix}.
\]
By (\ref{EqnActionDualStar}), in $W^\star_{m,a}$ we have
\begin{equation}\label{EqnTorusWeight}
	\tau\star f^\wedge_{\underline{i}}=t^{a+w(\underline{i})} f^\wedge_{\underline{i}}.
\end{equation}

For any integer $a$ and positive integer $Q$, we denote by
\[
\langle a,Q\rangle\in \{0,\ldots,Q-1\}
\]
the unique element satisfying $a\equiv \langle a,Q\rangle\bmod Q$.
Then we have
\begin{equation}\label{EqnRemainderAddition}
	\langle a+a',Q\rangle\leq \langle a,Q\rangle+\langle a',Q\rangle
\end{equation}
for any $a,a'\in \bZ$.

For any integer $n\geq 0$, let $n_0=\langle n,p\rangle$. 
Following \cite[\S10.1.3]{Bon}, define $\cE(n)\subseteq \bZ$ inductively by
\begin{equation}\label{EqnDfnEn}
\cE(n)=\left\{
\begin{array}{ll}
	\{0\}& (n\in\{0,\ldots,p-1\}),\\
	p\cE\left(\frac{n-n_0}{p}\right) & (n\geq p\text{ and }n_0=p-1),\\
	p\cE\left(\frac{n-n_0}{p}\right)\sqcup \left(n_0+1+	p\cE\left(\frac{n-n_0-p}{p}\right)\right)\ & (n\geq p\text{ and }n_0\leq p-2).
\end{array}
\right.
\end{equation}
It is known that for any $a\in \cE(n)$, we have $a\geq 0$ and $n-2a\geq 0$ \cite[Proof of Proposition 10.1.18]{Bon}. 
By \cite[Proposition 3.4]{Ha_DMtHI}, for any integer $n\geq 0$, the Jordan--H\"{o}lder factors of the left $F[\mathit{GL}_2(F)]$-module $
(\Delta_n^\star)^\vee$
are
\begin{equation}\label{EqnJH}
\left\{W^\star_{n-2a,a}\ \middle|\ a\in\cE(n)\right\}
\end{equation}
(see also \cite[Corollary 2.4]{BGP}).

\begin{lem}\label{LemBoundRemainder}
	Let $m,n\geq 0$ be integers. Let $a\in \cE(n)$ satisfy $a<p^m$. Then we have
	\[
	a+\langle n-2a,p^m\rangle \leq p^m-1.
	\]
\end{lem}
\begin{proof}
	We proceed by induction on $m$. For $m=0$, we have $a=0$ and $\langle n-2a, p^m\rangle=0$, from which the assertion follows.
	
	Suppose $m>0$. 
	Let $n_0=\langle n,p\rangle$ and write $n=n_0+p n_1$ with some integer $n_1$. 
	If $n<p$, then (\ref{EqnDfnEn}) yields $a=0$ and the assertion is clear.
	
	Suppose $n\geq p$. By (\ref{EqnDfnEn}), we have either $a=pb$ for some $b\in \cE(n_1)$, or $a=n_0+1+pc$ for some $c\in \cE(n_1-1)$. In the former case, 
	(\ref{EqnRemainderAddition}) and $\langle n_0,p^m\rangle=n_0$ imply
	\[
	\begin{aligned}
	a+\langle n-2a,p^m\rangle&=pb+\langle n_0+p(n_1-2b),p^m\rangle\leq pb+n_0+\langle p(n_1-2b),p^m\rangle\\
	&=pb+n_0+p\langle n_1-2b,p^{m-1}\rangle.
	\end{aligned}
	\] 
	Since $b<p^{m-1}$, the induction hypothesis yields 
	\[
	b+\langle n_1-2b,p^{m-1}\rangle\leq p^{m-1}-1.
	\]
	Hence we obtain
	\[
	a+\langle n-2a,p^m\rangle\leq p(p^{m-1}-1)+n_0\leq p^m-1.
	\]
	
	In the latter case, we have $n_0\leq p-2$, so that $\langle p-2-n_0,p^m\rangle=p-2-n_0$. Then (\ref{EqnRemainderAddition}) gives
	\[
	\begin{aligned}
		a+\langle n-2a,p^m\rangle&=n_0+1+pc+\langle (p-2-n_0)+p(n_1-1-2c),p^m\rangle\\
		&\leq p-1+pc+\langle p(n_1-1-2c),p^m\rangle\\
		&=p-1+pc+p\langle n_1-1-2c,p^{m-1}\rangle.
	\end{aligned}
	\]
	Since $c<p^{m-1}$, the induction hypothesis shows
	\[
	a+\langle n-2a,p^m\rangle\leq p-1+p(p^{m-1}-1)=p^m-1.
	\]
	This proves the lemma.
\end{proof}



\section{Lower bound for the number of small slopes at level $\Gamma_1(t)$}\label{SecLB}

Let $k\geq 2$ be an integer and let $n=k-2$. For any $b\in \bF_q$ and $c\in \bF_q^\times$, let
\[
u_b=\begin{pmatrix}
	1&b\\0&1
\end{pmatrix},\quad v_c=\begin{pmatrix}
	1&-c\\c^{-1}&0
\end{pmatrix}.
\]
Define $\cB\in F[\mathit{SL}_2(\bF_q)]$ by
\[
\cB=\sum_{b\in \bF_q} [u_b]-\sum_{c\in \bF_q^\times} [v_c].
\]
We denote also by $\cB$ the image of $\cB$ under the natural homomorphism of $F$-algebras
\[
F[\mathit{SL}_2(\bF_q)]\to F[\mathit{GL}_2(F)].
\]
By \cite[Lemma 4.2]{Ha_DMtHI}, the action of $U_t$ on $S_k(\Gamma_1(t))$ is represented by the matrix
$\rho^\star_n(\cB\tau)$ with respect to some basis.

\begin{lem}\label{LemRankLowerBound}
	Let $K/F$ be a field extension.
	Let $V$ be a $K$-vector space of finite dimension and let $\rho_V: \mathit{SL}_2(\bF_q)\to \Aut(V)$ be a $K$-linear representation of $\mathit{SL}_2(\bF_q)$ 
	on 
	$V$.
	Then we have
	\[
	\rank(\rho_V(\cB))\geq \frac{\dim(V)}{q}.
	\]
\end{lem}
\begin{proof}
	Write $q=p^f$.
	Since extending scalars does not change ranks and dimensions, we may assume that $K$ is algebraically closed. 
	
	For any integer $l\geq 0$, let $\Delta_l$ be the $K$-subspace of the polynomial ring $K[X,Y]$ consisting of homogeneous polynomials of degree $l$.
	Define an action of $\mathit{SL}_2(\bF_q)$ on $\Delta_l$ by
	\[
	g\circ P(X,Y)=P((X,Y)g)
	\]
	for any $g\in \mathit{SL}_2(\bF_q)$ and $P(X,Y)\in \Delta_l$.
	By Steinberg's tensor product theorem \cite[Theorem 10.1.8]{Bon}, any irreducible representation of $\mathit{SL}_2(\bF_q)$ over $K$
	is isomorphic to
	\[
	V_{\underline{l}}=\bigotimes_{\nu=0}^{f-1}\Delta_{l_\nu}^{(\nu)},\quad \underline{l}=(l_\nu)_\nu\in \{0,\ldots,p-1\}^f,
	\]
	where $(\nu)$ means the Frobenius twist by $x\mapsto x^{p^\nu}$.
	We have
	\begin{equation}\label{EqnSteinbergDimBound}
	d_{\underline{l}}:=\dim(V_{\underline{l}})=\prod_{\nu=0}^{f-1}(l_\nu+1)\leq p^f=q.
	\end{equation}
	
	Consider the basis of $V_{\underline{l}}$
	\[
	f_{\underline{i}}=X^{l_0-i_0}Y^{i_0}\otimes\cdots\otimes X^{l_{f-1}-i_{f-1}}Y^{i_{f-1}},
	\]
	where the indices
	\[
	 \underline{i}=(i_\nu)_\nu\in \{0,\ldots, l_0\}\times\cdots 
	\times\{0,\ldots,l_{f-1}\}
	\]
	are ordered in the colexicographic order. We denote by
	\[
	\rho_{V_{\underline{l}}}:\mathit{SL}_2(\bF_q)\to \mathit{GL}_{d_{\underline{l}}}(K)
	\]
	the matrix representation of the action of $\mathit{SL}_2(\bF_q)$ on $V_{\underline{l}}$ with respect to this ordered basis.
	Since
	\[
	u_b\circ X=X,\quad v_c\circ X=X+c^{-1}Y,
	\]
	we have
	\[
	\rho_{V_{\underline{l}}}(\cB)_{0,0}=\sum_{b\in \bF_q}1-\sum_{c\in \bF_q^\times}1=1.
	\]
	In particular, the element $\cB$ acts on $V_{\underline{l}}$ nontrivially and
	\begin{equation}\label{EqnJHBActionNonTriv}
	\rank(\rho_{V_{\underline{l}}}(\cB))\geq 1.
	\end{equation}
	
	Let
	\[
	V_{\underline{l}^1},\ldots, V_{\underline{l}^N}
	\]
	be the Jordan--H\"{o}lder factors of the left $K[\mathit{SL}_2(\bF_q)]$-module $V$. We can take a basis of $V$ for which the representing matrix of the action 
	of $\cB$ is a block upper triangular matrix whose diagonal blocks are the $\rho_{V_{\underline{l}^i}}(\cB)$. Then (\ref{EqnJHBActionNonTriv}) gives
	\[
	\rank(\rho_V(\cB))\geq \sum_{i=1}^N \rank(\rho_{V_{\underline{l}^i}}(\cB))\geq N.
	\]
	Since (\ref{EqnSteinbergDimBound}) yields
	\[
	\dim(V)=\sum_{i=1}^N \dim(V_{\underline{l}^i})\leq Nq,
	\]
	we obtain the asserted inequality.
\end{proof}

Let $m\geq 0$ be an integer and let $P=p^m$.
Let 
\[
a\in \cE(n),\quad l=n-2a,\quad \bar{l}=\langle l,P\rangle.
\]
Let $l=\sum_{\nu=0}^{\mu} l_\nu p^\nu$ be the base-$p$ expansion of $l$. Put $l_\nu=0$ for any $\nu>\mu$, so that $\bar{l}=\sum_{\nu=0}^{m-1}l_\nu p^\nu$. 
We likewise extend each indexing tuple by zeros, and take empty products to be one.
Define
\[
\begin{aligned}
J_{a}^{P}&:=\{\underline{i}\in \{0,\ldots,l_0\}\times\cdots\times\{0,\ldots,l_\mu\}\mid w(\underline{i})<P\},\\
d_{a}^{P}&:=|J_a^P|=\prod_{\nu=0}^{m-1}(l_\nu+1).
\end{aligned}
\]
Then, for any $\underline{i}\in \{0,\ldots,l_0\}\times\cdots\times\{0,\ldots,l_\mu\}$, we have 
$\underline{i}\in J_{a}^{P}$ if and only if $i_\nu=0$ for any $\nu\geq m$. Moreover, we have
\begin{equation}\label{EqnIPWeightVSLbar}
	\underline{i}\in J_a^P\quad \Leftrightarrow \quad w(\underline{i})\leq \bar{l}.
\end{equation}

\begin{lem}\label{LemIPWeights}
	For any $\underline{i}\in \{0,\ldots,l_0\}\times\cdots\times\{0,\ldots,l_\mu\}$,
	the following are equivalent.
	\begin{enumerate}
		\item\label{LemIPWeights_sum} $a+w(\underline{i})\leq P-1$.
		\item\label{LemIPWeights_ineqs}  $a<P$ and $w(\underline{i})<P$.
	\end{enumerate}
\end{lem}
\begin{proof}
	Since $a$ and $w(\underline{i})$ are nonnegative integers, (\ref{LemIPWeights_sum}) implies (\ref{LemIPWeights_ineqs}). Conversely, assume 
	(\ref{LemIPWeights_ineqs}). Then (\ref{EqnIPWeightVSLbar}) and Lemma \ref{LemBoundRemainder} yield
	\[
	a+w(\underline{i})\leq a+\bar{l}=a+\langle n-2a,P\rangle\leq P-1.
	\]
	This shows (\ref{LemIPWeights_sum}).
\end{proof}

\begin{lem}\label{LemSumP}
	If $n\geq P-1$, then we have
	\[
	\sum_{a\in \cE(n),\; a<P}d_a^P=P.
	\]
\end{lem}
\begin{proof}
	By (\ref{EqnActionDualStar}), the $t$-adic valuations of eigenvalues of $\tau$ on $(\Delta_n^\star)^\vee$ are
	\[
	0,1,\ldots, n,
	\]
	each with multiplicity one. Since we are assuming $n\geq P-1$, we have exactly $P$ eigenvalues whose $t$-adic valuation is less than $P$.
	Let $m_a^P$ be the number of eigenvalues of $\tau$ on $W^\star_{n-2a,a}$ whose 
	$t$-adic valuation is less than $P$. By (\ref{EqnJH}), we have 
	\[
	P=\sum_{a\in \cE(n)}m_a^P. 
	\]
	 
	On the other hand,
	(\ref{EqnTorusWeight}) and Lemma \ref{LemIPWeights} show that an eigenvalue of $\tau$ 
	with $t$-adic valuation less than $P$ occurs in $W^\star_{n-2a,a}$ only if $a<P$, and
	in that case, $m_a^P$ equals
	the number of the $\underline{i}$ satisfying $w(\underline{i})<P$. Hence we obtain
	\[
	P=\sum_{a\in \cE(n)}m_a^P=\sum_{a\in \cE(n),\; a<P} d_a^P. 
	\]
\end{proof}
	
\begin{lem}\label{LemSubmatSmallSlope}
	Let $\rho^\star_{l,a}(\cB)_{J_a^{P}}$ be the principal submatrix of $\rho^\star_{l,a}(\cB)$ for $J_a^P$. Then we have
	\[
	\rho^\star_{l,a}(\cB)_{J_a^{P}}=\rho^\star_{\bar{l},0}(\cB).
	\]
\end{lem}
\begin{proof}
	Let $\underline{i},\underline{j}\in J_a^P$. Then $i_\nu=j_\nu=0$ for any $\nu\geq m$. Note that $\det(u_b)=\det(v_c)=1$. 
	By (\ref{EqnActionDualStar}), we have
	\[
	\begin{aligned}
		\rho^\star_{l,a}(u_b)_{\underline{i},\underline{j}}&=f_{\underline{j}}^\wedge\left(\bigotimes_{\nu=0}^\mu (X+b^{p^\nu}Y)^{l_\nu-i_\nu}Y^{i_\nu}\right)\\
		&=\prod_{\nu=0}^{m-1}(X^{l_\nu-j_\nu}Y^{j_\nu})^\vee( (X+b^{p^\nu}Y)^{l_\nu-i_\nu}Y^{i_\nu})\cdot \prod_{\nu= m}^\mu (X^{l_\nu})^\vee((X+b^{p^\nu}
		Y)^{l_\nu}).
	\end{aligned}
	\]
	Since $(X^{l_\nu})^\vee((X+b^{p^\nu}Y)^{l_\nu})=1$, by (\ref{EqnIPWeightVSLbar}) this equals 
	\[
	\prod_{\nu=0}^{m-1}(X^{l_\nu-j_\nu}Y^{j_\nu})^\vee( (X+b^{p^\nu}Y)^{l_\nu-i_\nu}Y^{i_\nu})=\rho^\star_{\bar{l},0}(u_b)_{\underline{i},\underline{j}}.
	\]
	Similarly, for $v_c$ we have
	\[
	\begin{aligned}
		\rho^\star_{l,a}(v_c)_{\underline{i},\underline{j}}&=f_{\underline{j}}^\wedge\left(\bigotimes_{\nu=0}^\mu (X-c^{p^\nu}Y)^{l_\nu-i_\nu}(c^{-p^\nu}X)^{i_\nu}
		\right)\\
		&=\prod_{\nu=0}^{m-1}(X^{l_\nu-j_\nu}Y^{j_\nu})^\vee((X-c^{p^\nu}Y)^{l_\nu-i_\nu}(c^{-p^\nu}X)^{i_\nu})\cdot \prod_{\nu= m}^\mu (X^{l_\nu})^\vee((X-
		c^{p^\nu}Y)^{l_\nu})\\
		&=\rho^\star_{\bar{l},0}(v_c)_{\underline{i},\underline{j}}.
	\end{aligned}
	\]
	This proves the lemma.
\end{proof}

\begin{cor}\label{CorRankLowerBound}
	\[
	\rank(\rho^\star_{l,a}(\cB)_{J_a^{P}})\geq \frac{d_a^P}{q}.
	\]
\end{cor}
\begin{proof}
	By Lemma \ref{LemSubmatSmallSlope}, we have
	\[
		\rank(\rho^\star_{l,a}(\cB)_{J_a^{P}})=	\rank(\rho^\star_{\bar{l},0}(\cB)).
	\]
	Note that $\rho^\star_{\bar{l},0}(\cB)$ equals the image of $\cB$ under the homomorphism 
	\[
	F[\mathit{SL}_2(\bF_q)] \to \End(W^\star_{\bar{l},0})
	\]
	associated with 
	the restriction of the representation $\rho^\star_{\bar{l},0}$ to the subgroup $\mathit{SL}_2(\bF_q)\subseteq \mathit{GL}_2(F)$.
	Then Lemma \ref{LemRankLowerBound} yields
	\[
	\rank(\rho^\star_{\bar{l},0}(\cB))\geq \frac{\dim(W^\star_{\bar{l},0})}{q}.
	\]
	Since $\dim(W^\star_{\bar{l},0})=\prod_{\nu=0}^{m-1}(l_\nu+1)=d_a^P$, the corollary follows.
\end{proof}

For any $e\in \{0,\ldots, q-2\}$, let
\[
\begin{gathered}
	J_{a,e}:=\{\underline{i}\in \{0,\ldots,l_0\}\times \cdots \times\{0,\ldots,l_\mu\}\mid w(\underline{i})\equiv e\bmod q-1\},\\
	W^\star_{l,a,e}:=\langle f^\wedge_{\underline{i}}\mid \underline{i}\in J_{a,e}\rangle.
\end{gathered}
\]
Let $d_{a,e}=|J_{a,e}|$ and
\[
T_{a,e}^\wedge=(f_{\underline{i}}^\wedge)_{\underline{i}\in J_{a,e}}, 
\]
where we give $J_{a,e}$ the colexicographic order. Then $T_{a,e}^\wedge$ forms an ordered basis of 
the $F$-vector space $W^\star_{l,a,e}$ of dimension $d_{a,e}$. 
By \cite[Lemma 4.5]{Ha_DMtHI}, the subspace $W^\star_{l,a,e}$ is stabilized by the actions of $\cB$ and $\tau$ on $W^\star_{l,a}$.
With respect to the ordered basis $T_{a,e}^\wedge$, the actions of $\cB$ and $\cB\tau$ are represented by the principal submatrices
\[
\rho^\star_{l,a,e}(\cB)=\rho^\star_{l,a}(\cB)_{J_{a,e}},\quad \rho^\star_{l,a,e}(\cB\tau)=\rho^\star_{l,a}(\cB\tau)_{J_{a,e}}
\]
for $J_{a,e}$, respectively. If $J_{a,e}=\emptyset$, then $W^\star_{l,a,e}=0$ and this subspace contributes no slopes.

By \cite[Corollary 4.8]{Ha_DMtHI}, the rank profile matrix $R_{l,a,e}$ of $\rho^\star_{l,a,e}(\cB)$ is symmetric.
Let $J^\times_{a,e}$ be the subset of $J_{a,e}$ consisting of $\underline{i}$ such that the $\underline{i}$-th row of $R_{l,a,e}$ is nonzero, and let
\[
\sigma:J^\times_{a,e}\to J^\times_{a,e}
\]
be the involution associated with $R_{l,a,e}$ \cite[\S2]{Ha_DMtHI}. 
By \cite[Theorem 5.1]{Ha_DMtHI}, the multiset of finite 
slopes of $\rho^\star_{l,a,e}(\cB\tau)$
equals
\begin{equation}\label{EqnSlopeFormula}
\left\{a+\frac{w(\underline{i})+w(\sigma(\underline{i}))}{2}\:\middle|\; \underline{i}\in J^\times_{a,e}\right\}.
\end{equation}

Let
\[
J_{a,e}^P=\{\underline{i}\in J_{a,e}\mid w(\underline{i})<P\}.
\]
Then we have
\begin{equation}\label{EqnDecompJPaE}
	J^P_a=\coprod_{e=0}^{q-2} J_{a,e}^P.
\end{equation}

\begin{lem}\label{LemNumberOfSmallSlopesForE}
	Let $N^{\leq P-1}_{a,e}$ be the number of finite slopes at most $P-1$ of $\rho^\star_{l,a,e}(\cB\tau)$ in $W^\star_{l,a,e}$, counted with multiplicity. If 
	$a<P$, then we have
	\[
	N^{\leq P-1}_{a,e}\geq \rank(\rho^\star_{l,a,e}(\cB)_{J_{a,e}^P}),
	\]
	where $\rho^\star_{l,a,e}(\cB)_{J_{a,e}^P}$ is the principal submatrix of $\rho^\star_{l,a,e}(\cB)$ for $J_{a,e}^P$.
\end{lem}
\begin{proof}
	By \cite[(3.3)]{Ha_DMtHI}, the principal submatrix $\rho^\star_{l,a,e}(\cB)_{J_{a,e}^P}$ of $\rho^\star_{l,a,e}(\cB)$ for $J_{a,e}^P$ is one of 
	its northwest submatrices. By \cite[Lemma 2.1]{Ha_DMtHI}, the rank of $\rho^\star_{l,a,e}(\cB)_{J_{a,e}^P}$ equals the number of pivots of $R_{l,a,e}$ lying
	in that northwest square. Namely,
	we have
	\[
	\rank(\rho^\star_{l,a,e}(\cB)_{J_{a,e}^P})=|\Supp(R_{l,a,e}) \cap (J_{a,e}^P\times J_{a,e}^P)|.
	\]
	Let $(\underline{i},\sigma(\underline{i}))\in \Supp(R_{l,a,e}) \cap (J_{a,e}^P\times J_{a,e}^P)$, so that $\underline{i}\in J_{a,e}^\times$. 
	Since we are assuming $a<P$, Lemma \ref{LemIPWeights} shows 
	$a+w(\underline{i})\leq P-1$ and $a+w(\sigma(\underline{i}))\leq P-1$. Thus
	\[
	a+\frac{w(\underline{i})+w(\sigma(\underline{i}))}{2}\leq P-1,
	\]
	which means that the slope indexed by $\underline{i}$ in (\ref{EqnSlopeFormula}) is at most $P-1$.
	Since $R_{l,a,e}$ is a subpermutation matrix, the map
	\[
	\prjt_1:\Supp(R_{l,a,e}) \cap (J_{a,e}^P\times J_{a,e}^P)\to J_{a,e}^\times,\quad (\underline{i},\sigma(\underline{i}))\mapsto \underline{i}
	\]
	is injective. Thus we obtain
	\[
	N^{\leq P-1}_{a,e}\geq |\prjt_1(\Supp(R_{l,a,e}) \cap (J_{a,e}^P\times J_{a,e}^P))|=\rank(\rho^\star_{l,a,e}(\cB)_{J_{a,e}^P}).
	\]
	This proves the lemma.
\end{proof}

Write
\[
\lambda_1(\Gamma_1(t^r),k)\leq \lambda_2(\Gamma_1(t^r),k)\leq\cdots
\]
for the finite slopes of $U_t$ in $S_k(\Gamma_1(t^r))$, counted with multiplicity. 
We also write $\lambda_s(k)=\lambda_s(\Gamma_1(t),k)$.
For any $C\in \bQ_{\geq 0}$, we denote by $N^{\leq C}$ the number of finite slopes at most $C$ of $U_t$ in $S_k(\Gamma_1(t))$, counted with multiplicity.

\begin{lem}\label{LemNCBound}
	\[
	N^{\leq C}\leq 2C+1.
	\]
\end{lem}
\begin{proof}
	Put $h=N^{\leq C}$. 
	If $h=0$, then the assertion is clear. Thus we may assume $h>0$.
	By \cite[(4.1)]{Ha_DMtHI}, a representing matrix of $U_t$ on $S_k(\Gamma_1(t))$ is such that for any integer $i\geq 0$, 
	every entry in the $i$-th column of the matrix
	lies in $\bF_q t^i$. 
	For any integer $s\geq 1$, \cite[Lemma 2.2]{Ha_GVt} implies that the $s$-th smallest elementary divisor of this matrix is at least $s-1$. 
	Since $\lambda_h(k)\leq C$, \cite[Theorem 4.3.8]{Ked} gives
	\[
	hC\geq \sum_{s=1}^h \lambda_s(k)\geq  \sum_{s=1}^h (s-1)\geq \frac{h(h-1)}{2}.
	\]
	Hence $h\leq 2C+1$.
\end{proof}

\begin{prop}\label{PropNumberOfSmallSlopes}
	If $n\geq P-1$, then we have
	\[
	N^{\leq P-1}\geq \left\lceil \frac{P}{q}\right\rceil.
	\] 
\end{prop}
\begin{proof}
	For any $a\in \cE(n)$, we denote by $N_{a}^{\leq P-1}$ the number of finite slopes at most $P-1$ of $\rho^\star_{n-2a,a}(\cB\tau)$ in 
	$W^\star_{n-2a,a}
	$, counted with multiplicity.
	By (\ref{EqnJH}), we have
	\[
	N^{\leq P-1}=\sum_{a\in \cE(n)} N^{\leq P-1}_a\geq \sum_{a\in \cE(n),\; a<P} N^{\leq P-1}_a.
	\]
	Since $W^\star_{n-2a,a,e}$ is stable under the actions of $\cB\tau$ and $\cB$ on $W^\star_{n-2a,a}$, Lemma \ref{LemNumberOfSmallSlopesForE} and 
	(\ref{EqnDecompJPaE}) yield
	\[
	\begin{aligned}
	\sum_{a\in \cE(n),\; a<P}N^{\leq P-1}_{a}&=\sum_{a\in \cE(n),\; a<P} \sum_{e=0}^{q-2} N^{\leq P-1}_{a,e}\\
	&\geq \sum_{a\in \cE(n),\; a<P} \sum_{e=0}^{q-2}
	\rank(\rho^\star_{n-2a,a,e}(\cB)_{J_{a,e}^P})\\
	&=\sum_{a\in \cE(n),\; a<P}\rank(\rho^\star_{n-2a,a}(\cB)_{J_{a}^P}).
	\end{aligned}
	\]
	Since we are assuming $n\geq P-1$, Corollary \ref{CorRankLowerBound} and Lemma \ref{LemSumP} give
	\[
	\sum_{a\in \cE(n),\; a<P}\rank(\rho^\star_{n-2a,a}(\cB)_{J_{a}^P})\geq \frac{1}{q}\sum_{a\in \cE(n),\; a<P}d_a^P=\frac{P}{q}.
	\]
	Since $N^{\leq P-1}$ is an integer, the proposition follows.
	
\end{proof}



\section{Proof of the main theorem}\label{SecPfThmMain}

Write $\alpha_s(k)=\alpha_s(\Gamma_1(t),k)$.

\begin{thm}\label{ThmUniformBound}
	\begin{enumerate}
		\item\label{ThmUniformBound_Multi} For any integer $s\geq 1$, choose a $p$-power $P$ satisfying
		$\left\lceil\frac{P}{q}\right\rceil\geq s$.
		Then we have
		\[
		k\geq P+1\quad \Rightarrow \quad \lambda_s(k)\leq P-1.
		\]
		\item\label{ThmUniformBound_Dist} For any integer $s\geq 1$, set $P_s=(pq)^{s-1}$. Then we have
		\[
		k\geq P_s+1\quad \Rightarrow \quad \alpha_s(k)\leq P_s-1.
		\]
	\end{enumerate}
\end{thm}
\begin{proof}
	If $k\geq P+1$, then $n=k-2\geq P-1$ and Proposition \ref{PropNumberOfSmallSlopes} implies that there exist at least $s$ finite slopes at most $P-1$ of
	$U_t$ in $S_k(\Gamma_1(t))$,
	counted with multiplicity. This 
	proves (\ref{ThmUniformBound_Multi}).
	
	We show (\ref{ThmUniformBound_Dist}) by induction on $s$. For $s=1$ and $P_1=1$, \cite[Lemma 2.4]{Ha_GVt} shows $\alpha_1(k)=0$ for any $k\geq 2$ and 
	(\ref{ThmUniformBound_Dist}) follows for this case.
	
	Suppose that $s\geq 2$ and (\ref{ThmUniformBound_Dist}) holds for $s-1$. Take any integer $k\geq P_s+1$. Since $P_s+1\geq P_{s-1}+1$, the induction hypothesis
	shows that there exist at least $s-1$ distinct slopes at most $P_{s-1}-1$ of $U_t$ in $S_k(\Gamma_1(t))$. 
	By Lemma \ref{LemNCBound}, the number $N^{\leq P_{s-1}-1}$ of slopes at most 
	$P_{s-1}-1$ counted with multiplicity satisfies
	\[
	N^{\leq P_{s-1}-1}\leq 2P_{s-1}-1.
	\] 
	On the other hand, since $k\geq P_s+1$, we have $n\geq P_s-1$ and Proposition \ref{PropNumberOfSmallSlopes} shows 
	\[
	N^{\leq P_s-1}\geq \frac{P_s}{q}=pP_{s-1}\geq 2P_{s-1}.
	\]
	Thus there exists a slope in the interval $(P_{s-1}-1,P_s-1]$.
	Hence there exist at least $s$ distinct slopes at most $P_s-1$, which proves (\ref{ThmUniformBound_Dist}).
\end{proof}

\begin{thm}\label{ThmPeriodicity}
	Let $s\geq 1$ be an integer and let $C=P_s-1$ for the constant $P_s$ in Theorem \ref{ThmUniformBound} (\ref{ThmUniformBound_Dist}). 
	Let $N\geq 1$ be an integer satisfying
	\[
	p^{N}>\frac{1}{2}\left(C+\frac{1}{2}\right)^2.
	\] 
	Then, for any integer $k\geq C+2$, there exist at least $s$
	distinct finite slopes of $U_t$ in $S_k(\Gamma_1(t^r))$ and
	\[
	\begin{aligned}
	\alpha_s(\Gamma_1(t^r),k)&=\alpha_s(\Gamma_1(t^r),k+p^N),\\
	d(\Gamma_1(t^r),k,\alpha_s(\Gamma_1(t^r),k))&=d(\Gamma_1(t^r),k+p^N,\alpha_s(\Gamma_1(t^r),k+p^N)).
	\end{aligned}
	\]
\end{thm}
\begin{proof}
	By \cite[Theorem 1.1 (1)]{Ha_DMDia}, applied with $\frn=1$ and $\wp=t$, the sets of finite slopes of $U_t$ on $S_k(\Gamma_1(t^r))$ and $S_k(\Gamma_1(t))$ 
	coincide for any $k\geq 2$. Moreover, for any element $\alpha$ of this set, we have 
	\[
	d(\Gamma_1(t^r),k,\alpha)=q^{r-1}d(\Gamma_1(t),k,\alpha).
	\]
	Thus we may assume $r=1$.
	
	Since $k\geq C+2=P_{s}+1$, Theorem \ref{ThmUniformBound} (\ref{ThmUniformBound_Dist}) yields $\alpha_s(k)\leq P_s-1=C$. This means that there exist at least 
	$s$
	distinct finite slopes at most $C$ in $S_k(\Gamma_1(t))$. 
	
	Let $\alpha\in \bQ$ satisfy $0\leq \alpha\leq C$, so that $\alpha<k-1$ and $\frac{1}{2}(\alpha+\frac{1}{2})^2<p^N$. 
	By \cite[Corollary 3.17]{Ha_DMBF}, we have
	\[
	d(\Gamma_1(t),k,\alpha)=d(\Gamma_1(t),k+p^N,\alpha).
	\]
	Thus the multisets of slopes at most $C$ coincide at the weights $k$ and $k+p^N$. In particular, the $s$-th smallest distinct finite slope and its multiplicity 
	agree at the 
	two weights.
\end{proof}

\begin{rmk}\label{RmkNotSharp}
	The choices of $C$ and $N$ in Theorem \ref{ThmPeriodicity} are not optimal. For $p=q=2$, we can infer from the table in \cite[\S4]{Ha_GVt} that the third 
	smallest distinct finite slope exists for $k\geq 6$ and 
	the 
	smallest period is $8$ for those slopes. We can prove this using \cite[Corollary 3.17]{Ha_DMBF}: for any slope at most $4$, this corollary implies that any 
	such slope occurs in every $16$ weights, and from the 
	table we see 
	that 
	there is no third smallest distinct slope more than $4$ in the first cycle of $k=6,\ldots, 21$. Thus those slopes are periodic with period $16$, whereas the 
	table shows that the $16$-term cycle is the repetition of an $8$-term cycle but not of a $4$-term cycle. 
	
	On the other hand, for $s=3$, we have $C=15$ and we may choose $N=7$, so that the asserted period is $128$ for $k\geq 17$. It would be interesting to improve 
	Theorem \ref{ThmPeriodicity} so that it produces the smallest periods and the smallest weights from which periodicity holds.
\end{rmk}



\end{document}